%% file: kaplan_conjecture.tex
\documentclass[11pt]{article}
\usepackage[margin=1.25in]{geometry}
\usepackage[T1]{fontenc}
\usepackage[utf8]{inputenc}
\usepackage{lmodern}
\usepackage{amsmath,amssymb,amsthm,mathtools}
\usepackage[dvipsnames]{xcolor}
\usepackage{graphicx}
\DeclareUnicodeCharacter{00B7}{\ensuremath{\cdot}}
\DeclareUnicodeCharacter{25B8}{\ensuremath{\blacktriangleright}}
\DeclareUnicodeCharacter{27E8}{\ensuremath{\langle}}
\DeclareUnicodeCharacter{27E9}{\ensuremath{\rangle}}
\usepackage{tikz}
\usetikzlibrary{calc,arrows.meta,patterns.meta,shapes.geometric}
\definecolor{setred}{RGB}{214,40,57}\definecolor{setgreen}{RGB}{0,140,69}\definecolor{setpurple}{RGB}{98,40,140}
\usepackage{fancyvrb,fvextra}

\makeatletter
\def\PY@reset{\let\PY@it=\relax \let\PY@bf=\relax%
    \let\PY@ul=\relax \let\PY@tc=\relax%
    \let\PY@bc=\relax \let\PY@ff=\relax}
\def\PY@tok#1{\csname PY@tok@#1\endcsname}
\def\PY@toks#1+{\ifx\relax#1\empty\else%
    \PY@tok{#1}\expandafter\PY@toks\fi}
\def\PY@do#1{\PY@bc{\PY@tc{\PY@ul{%
    \PY@it{\PY@bf{\PY@ff{#1}}}}}}}
\def\PY#1#2{\PY@reset\PY@toks#1+\relax+\PY@do{#2}}

\@namedef{PY@tok@w}{\def\PY@tc##1{\textcolor[rgb]{0.73,0.73,0.73}{##1}}}
\@namedef{PY@tok@c}{\let\PY@it=\textit\def\PY@tc##1{\textcolor[rgb]{0.24,0.48,0.48}{##1}}}
\@namedef{PY@tok@cp}{\def\PY@tc##1{\textcolor[rgb]{0.61,0.40,0.00}{##1}}}
\@namedef{PY@tok@k}{\let\PY@bf=\textbf\def\PY@tc##1{\textcolor[rgb]{0.00,0.50,0.00}{##1}}}
\@namedef{PY@tok@kp}{\def\PY@tc##1{\textcolor[rgb]{0.00,0.50,0.00}{##1}}}
\@namedef{PY@tok@kt}{\def\PY@tc##1{\textcolor[rgb]{0.69,0.00,0.25}{##1}}}
\@namedef{PY@tok@o}{\def\PY@tc##1{\textcolor[rgb]{0.40,0.40,0.40}{##1}}}
\@namedef{PY@tok@ow}{\let\PY@bf=\textbf\def\PY@tc##1{\textcolor[rgb]{0.67,0.13,1.00}{##1}}}
\@namedef{PY@tok@nb}{\def\PY@tc##1{\textcolor[rgb]{0.00,0.50,0.00}{##1}}}
\@namedef{PY@tok@nf}{\def\PY@tc##1{\textcolor[rgb]{0.00,0.00,1.00}{##1}}}
\@namedef{PY@tok@nc}{\let\PY@bf=\textbf\def\PY@tc##1{\textcolor[rgb]{0.00,0.00,1.00}{##1}}}
\@namedef{PY@tok@nn}{\let\PY@bf=\textbf\def\PY@tc##1{\textcolor[rgb]{0.00,0.00,1.00}{##1}}}
\@namedef{PY@tok@ne}{\let\PY@bf=\textbf\def\PY@tc##1{\textcolor[rgb]{0.80,0.25,0.22}{##1}}}
\@namedef{PY@tok@nv}{\def\PY@tc##1{\textcolor[rgb]{0.10,0.09,0.49}{##1}}}
\@namedef{PY@tok@no}{\def\PY@tc##1{\textcolor[rgb]{0.53,0.00,0.00}{##1}}}
\@namedef{PY@tok@nl}{\def\PY@tc##1{\textcolor[rgb]{0.46,0.46,0.00}{##1}}}
\@namedef{PY@tok@ni}{\let\PY@bf=\textbf\def\PY@tc##1{\textcolor[rgb]{0.44,0.44,0.44}{##1}}}
\@namedef{PY@tok@na}{\def\PY@tc##1{\textcolor[rgb]{0.41,0.47,0.13}{##1}}}
\@namedef{PY@tok@nt}{\let\PY@bf=\textbf\def\PY@tc##1{\textcolor[rgb]{0.00,0.50,0.00}{##1}}}
\@namedef{PY@tok@nd}{\def\PY@tc##1{\textcolor[rgb]{0.67,0.13,1.00}{##1}}}
\@namedef{PY@tok@s}{\def\PY@tc##1{\textcolor[rgb]{0.73,0.13,0.13}{##1}}}
\@namedef{PY@tok@sd}{\let\PY@it=\textit\def\PY@tc##1{\textcolor[rgb]{0.73,0.13,0.13}{##1}}}
\@namedef{PY@tok@si}{\let\PY@bf=\textbf\def\PY@tc##1{\textcolor[rgb]{0.64,0.35,0.47}{##1}}}
\@namedef{PY@tok@se}{\let\PY@bf=\textbf\def\PY@tc##1{\textcolor[rgb]{0.67,0.36,0.12}{##1}}}
\@namedef{PY@tok@sr}{\def\PY@tc##1{\textcolor[rgb]{0.64,0.35,0.47}{##1}}}
\@namedef{PY@tok@ss}{\def\PY@tc##1{\textcolor[rgb]{0.10,0.09,0.49}{##1}}}
\@namedef{PY@tok@sx}{\def\PY@tc##1{\textcolor[rgb]{0.00,0.50,0.00}{##1}}}
\@namedef{PY@tok@m}{\def\PY@tc##1{\textcolor[rgb]{0.40,0.40,0.40}{##1}}}
\@namedef{PY@tok@gh}{\let\PY@bf=\textbf\def\PY@tc##1{\textcolor[rgb]{0.00,0.00,0.50}{##1}}}
\@namedef{PY@tok@gu}{\let\PY@bf=\textbf\def\PY@tc##1{\textcolor[rgb]{0.50,0.00,0.50}{##1}}}
\@namedef{PY@tok@gd}{\def\PY@tc##1{\textcolor[rgb]{0.63,0.00,0.00}{##1}}}
\@namedef{PY@tok@gi}{\def\PY@tc##1{\textcolor[rgb]{0.00,0.52,0.00}{##1}}}
\@namedef{PY@tok@gr}{\def\PY@tc##1{\textcolor[rgb]{0.89,0.00,0.00}{##1}}}
\@namedef{PY@tok@ge}{\let\PY@it=\textit}
\@namedef{PY@tok@gs}{\let\PY@bf=\textbf}
\@namedef{PY@tok@ges}{\let\PY@bf=\textbf\let\PY@it=\textit}
\@namedef{PY@tok@gp}{\let\PY@bf=\textbf\def\PY@tc##1{\textcolor[rgb]{0.00,0.00,0.50}{##1}}}
\@namedef{PY@tok@go}{\def\PY@tc##1{\textcolor[rgb]{0.44,0.44,0.44}{##1}}}
\@namedef{PY@tok@gt}{\def\PY@tc##1{\textcolor[rgb]{0.00,0.27,0.87}{##1}}}
\@namedef{PY@tok@err}{\def\PY@bc##1{{\setlength{\fboxsep}{\string -\fboxrule}\fcolorbox[rgb]{1.00,0.00,0.00}{1,1,1}{\strut ##1}}}}
\@namedef{PY@tok@kc}{\let\PY@bf=\textbf\def\PY@tc##1{\textcolor[rgb]{0.00,0.50,0.00}{##1}}}
\@namedef{PY@tok@kd}{\let\PY@bf=\textbf\def\PY@tc##1{\textcolor[rgb]{0.00,0.50,0.00}{##1}}}
\@namedef{PY@tok@kn}{\let\PY@bf=\textbf\def\PY@tc##1{\textcolor[rgb]{0.00,0.50,0.00}{##1}}}
\@namedef{PY@tok@kr}{\let\PY@bf=\textbf\def\PY@tc##1{\textcolor[rgb]{0.00,0.50,0.00}{##1}}}
\@namedef{PY@tok@bp}{\def\PY@tc##1{\textcolor[rgb]{0.00,0.50,0.00}{##1}}}
\@namedef{PY@tok@fm}{\def\PY@tc##1{\textcolor[rgb]{0.00,0.00,1.00}{##1}}}
\@namedef{PY@tok@vc}{\def\PY@tc##1{\textcolor[rgb]{0.10,0.09,0.49}{##1}}}
\@namedef{PY@tok@vg}{\def\PY@tc##1{\textcolor[rgb]{0.10,0.09,0.49}{##1}}}
\@namedef{PY@tok@vi}{\def\PY@tc##1{\textcolor[rgb]{0.10,0.09,0.49}{##1}}}
\@namedef{PY@tok@vm}{\def\PY@tc##1{\textcolor[rgb]{0.10,0.09,0.49}{##1}}}
\@namedef{PY@tok@sa}{\def\PY@tc##1{\textcolor[rgb]{0.73,0.13,0.13}{##1}}}
\@namedef{PY@tok@sb}{\def\PY@tc##1{\textcolor[rgb]{0.73,0.13,0.13}{##1}}}
\@namedef{PY@tok@sc}{\def\PY@tc##1{\textcolor[rgb]{0.73,0.13,0.13}{##1}}}
\@namedef{PY@tok@dl}{\def\PY@tc##1{\textcolor[rgb]{0.73,0.13,0.13}{##1}}}
\@namedef{PY@tok@s2}{\def\PY@tc##1{\textcolor[rgb]{0.73,0.13,0.13}{##1}}}
\@namedef{PY@tok@sh}{\def\PY@tc##1{\textcolor[rgb]{0.73,0.13,0.13}{##1}}}
\@namedef{PY@tok@s1}{\def\PY@tc##1{\textcolor[rgb]{0.73,0.13,0.13}{##1}}}
\@namedef{PY@tok@mb}{\def\PY@tc##1{\textcolor[rgb]{0.40,0.40,0.40}{##1}}}
\@namedef{PY@tok@mf}{\def\PY@tc##1{\textcolor[rgb]{0.40,0.40,0.40}{##1}}}
\@namedef{PY@tok@mh}{\def\PY@tc##1{\textcolor[rgb]{0.40,0.40,0.40}{##1}}}
\@namedef{PY@tok@mi}{\def\PY@tc##1{\textcolor[rgb]{0.40,0.40,0.40}{##1}}}
\@namedef{PY@tok@il}{\def\PY@tc##1{\textcolor[rgb]{0.40,0.40,0.40}{##1}}}
\@namedef{PY@tok@mo}{\def\PY@tc##1{\textcolor[rgb]{0.40,0.40,0.40}{##1}}}
\@namedef{PY@tok@ch}{\let\PY@it=\textit\def\PY@tc##1{\textcolor[rgb]{0.24,0.48,0.48}{##1}}}
\@namedef{PY@tok@cm}{\let\PY@it=\textit\def\PY@tc##1{\textcolor[rgb]{0.24,0.48,0.48}{##1}}}
\@namedef{PY@tok@cpf}{\let\PY@it=\textit\def\PY@tc##1{\textcolor[rgb]{0.24,0.48,0.48}{##1}}}
\@namedef{PY@tok@c1}{\let\PY@it=\textit\def\PY@tc##1{\textcolor[rgb]{0.24,0.48,0.48}{##1}}}
\@namedef{PY@tok@cs}{\let\PY@it=\textit\def\PY@tc##1{\textcolor[rgb]{0.24,0.48,0.48}{##1}}}

\def\PYZob{\char`\{}
\def\PYZcb{\char`\}}

\def\PYZgt{\char`\>}

\makeatother

\DeclareUnicodeCharacter{2115}{\ensuremath{\mathbb{N}}}
\DeclareUnicodeCharacter{2192}{\ensuremath{\to}}
\DeclareUnicodeCharacter{2200}{\ensuremath{\forall}}
\DeclareUnicodeCharacter{2203}{\ensuremath{\exists}}
\DeclareUnicodeCharacter{2208}{\ensuremath{\in}}
\DeclareUnicodeCharacter{2211}{\ensuremath{\sum}}
\DeclareUnicodeCharacter{2227}{\ensuremath{\wedge}}
\DeclareUnicodeCharacter{2264}{\ensuremath{\le}}
\tikzset{every picture/.style={font=\sffamily\small},
  pt/.style={circle,fill=black,inner sep=0pt,minimum size=5pt},
  op/.style={circle,draw=black!35,fill=white,inner sep=0pt,minimum size=5pt},
  ln/.style={line width=1.4pt},
  mixed/.style={line width=1.1pt,dashed,draw=black!70},
  head/.style={font=\sffamily\small\bfseries},
  sub/.style={font=\sffamily\footnotesize}}
\newcommand{\gridpts}[2]{\foreach \x in {0,1,2}{\foreach \y in {0,1,2}{\node[op] at ($(#1)+(0.6*\x,0.6*\y)$) {};}}\foreach \p in {#2}{\node[pt] at ($(#1)+0.6*(\p)$) {};}}
\usepackage{booktabs,enumitem,microtype,longtable,array,float,needspace}
\usepackage[colorlinks,linkcolor=MidnightBlue,citecolor=MidnightBlue,urlcolor=MidnightBlue]{hyperref}
\usepackage[capitalise,nameinlink]{cleveref}
\newtheorem{theorem}{Theorem}[section]
\newtheorem{lemma}[theorem]{Lemma}

\newtheorem{corollary}[theorem]{Corollary}
\newtheorem{conjecture}[theorem]{Conjecture}
\AddToHook{env/lemma/begin}{\crefalias{theorem}{lemma}}
\AddToHook{env/proposition/begin}{\crefalias{theorem}{proposition}}
\AddToHook{env/corollary/begin}{\crefalias{theorem}{corollary}}
\AddToHook{env/conjecture/begin}{\crefalias{theorem}{conjecture}}
\AddToHook{env/definition/begin}{\crefalias{theorem}{definition}}
\AddToHook{env/remark/begin}{\crefalias{theorem}{remark}}
\crefname{conjecture}{Conjecture}{Conjectures}
\theoremstyle{definition}

\theoremstyle{remark}

\newcommand{\Ft}{\mathbb{F}_3}
\newcommand{\Lines}{\operatorname{L}}
\newcommand{\Mt}{M_3}

\newcommand{\lean}[1]{\texttt{\detokenize{#1}}}
\AddToHook{cmd/section/before}{\needspace{8\baselineskip}}
\AddToHook{cmd/subsection/before}{\needspace{6\baselineskip}}
\AddToHook{cmd/subsubsection/before}{\needspace{6\baselineskip}}
\AddToHook{env/lemma/before}{\needspace{6\baselineskip}}
\title{Kaplan's conjecture on lines in $\Ft^n$ for at most 27 points:\\ a machine-verified proof with AIProver}
\author{Logan Luna\qquad Vijay Ganesh\\[2pt] \small Georgia Institute of Technology \and Justin Stevens\\[2pt] \small Independent Researcher}
\date{}
\begin{document}
\maketitle
\begin{abstract}
Kaplan conjectured in 2012 that the maximum number of lines among $m$ points of $\Ft^n$ is attained in the smallest dimension that can contain $m$ points, so that additional dimensions never allow more lines. We prove that every set of $m\le27$ points of $\Ft^n$, in every dimension $n$, contains at most $\Mt(m)$ lines, where $\Mt(m)$ is the maximum in $\Ft^3$ (OEIS A380167), and the conjecture follows for $m\le27$. In the game SET, a card with $n$ properties is a point of $\Ft^n$ and a SET is a line. Consequently, adding properties never increases the maximum number of SETs among at most $27$ cards, and for four properties the maxima equal the three-property values, which confirms a conjecture of Stevens for $17\le m\le27$. The proof is by induction on the dimension. A set that leaves some translation unused projects to a lower dimension without losing lines, whereas a set that uses every translation is bounded by a count of lines through translations. The base cases in dimensions three and four are settled by counting pairs over all directions. Extremal sets are given explicitly with short proofs. The theorem is verified in Lean~4 with Mathlib, and its formal proof was produced with AIProver, an open-source, closed-model hybrid theorem proving toolchain.
\end{abstract}
{\setcounter{tocdepth}{1}\makeatletter\renewcommand*\l@section{\@dottedtocline{1}{0em}{2.3em}}\makeatother\small\tableofcontents}

\section{Introduction}\label{sec:result}

Let $\Ft=\mathbb Z/3\mathbb Z$. A card of the game SET with four properties is a point of $\Ft^4$ (\cref{fig:cards}). A \emph{line} of $\Ft^d$ is a set of three distinct points with sum zero, or equivalently a set $\{a,a+v,a+2v\}$ with $v\neq 0$. Two distinct points $x,y$ lie on exactly one line, whose third point is $-x-y$. For a finite set $S\subseteq\Ft^d$ let $\Lines(S)$ be the number of lines contained in $S$, which is the number of SETs among the cards of $S$.

\input{cards}

Kaplan~\cite{kaplan} asked, in the problem sessions of the Combinatorial and Additive Number Theory conferences collected by Miller, for the maximum number of lines among $m$ points of $\Ft^n$, and observed that it determines the minimum as well. He conjectured that this maximum does not depend on the dimension once the dimension is large enough to contain $m$ points.
\begin{conjecture}[Kaplan, Conjecture 2012.1]\label{conj:kaplan}
Let $m\ge1$ and $d=\lceil\log_3m\rceil$. For every $n\ge d$, the maximum number of lines among $m$ points of $\Ft^n$ equals the maximum among $m$ points of $\Ft^d$.
\end{conjecture}
A larger dimension provides more directions in which lines can run, and the conjecture asserts that these never help, since an extremal configuration always fits into the smallest space that holds it. For the game SET each coordinate is a property of the cards, so the conjecture says that adding properties to the deck never increases the maximum number of SETs among $m$ cards.

Let $\Mt(m)$ be the maximum number of lines among $m$ points of $\Ft^3$, recorded as sequence A380167 of the OEIS~\cite{oeis}. In the game SET, $\Mt(m)$ is the maximum number of SETs among $m$ cards with three properties. \Cref{tab:M3} lists its values for $m\le27$, the sizes treated in this paper.

\begin{table}[H]\centering\small
\setlength{\tabcolsep}{4.6pt}
\begin{tabular}{@{}l*{14}{c}@{}}\toprule
$m$ & 0 & 1 & 2 & 3 & 4 & 5 & 6 & 7 & 8 & 9 & 10 & 11 & 12 & 13\\\midrule
$\Mt(m)$ & 0 & 0 & 0 & 1 & 1 & 2 & 3 & 5 & 8 & 12 & 12 & 13 & 14 & 16\\\midrule[\heavyrulewidth]
$m$ & 14 & 15 & 16 & 17 & 18 & 19 & 20 & 21 & 22 & 23 & 24 & 25 & 26 & 27\\\midrule
$\Mt(m)$ & 19 & 23 & 26 & 30 & 36 & 41 & 47 & 54 & 62 & 71 & 81 & 92 & 104 & 117\\\bottomrule
\end{tabular}
\caption{The maximum number $\Mt(m)$ of lines among $m$ points of $\Ft^3$ (OEIS A380167), equivalently of SETs among $m$ cards with three properties, for $0\le m\le27$.}\label{tab:M3}
\end{table}

The main result of this paper is the following bound.

\begin{theorem}\label{thm:kaplan-bound}
For every $d\ge 0$ and every finite $S\subseteq\Ft^d$ with $|S|\le 27$, $\Lines(S)\le\Mt(|S|)$.
\end{theorem}

\begin{corollary}\label{cor:kaplan}
Let $1\le m\le 27$ and $d=\lceil\log_3 m\rceil$. For every $k\ge d$, the maximum number of lines among $m$ points of $\Ft^k$ equals the maximum number among $m$ points of $\Ft^d$, and both equal $\Mt(m)$.
\end{corollary}
\begin{proof}
The set $W_m$ of \cref{lem:small-witness} lies in a single point for $m=1$, in a line for $m\le3$, in a plane for $m\le 9$, and in $\Ft^3\times\{0\}$ for $m\le 27$. Hence $\Mt(m)$ is attained in dimension $d$, and therefore in every dimension $k\ge d$, while \cref{thm:kaplan-bound} gives the matching upper bound.
\end{proof}

In terms of cards, \cref{thm:kaplan-bound} and \cref{lem:small-witness} show that for $n\le27$ the maximum number of SETs among $n$ cards with four properties equals $\Mt(n)$. Stevens~\cite{stevens} proved this for $n\le16$ and conjectured it for larger $n$, so that the conjecture holds for $17\le n\le27$. The companion paper~\cite{companion} determines the maximum for four properties and the remaining sizes $28\le n\le81$.

\Cref{sec:aiprover} describes the toolchain that produced the formal proof. \Cref{sec:small} gives sets that attain the bound, with a proof by hand for each range, and \cref{sec:upper} proves the upper bound by induction on the dimension. \Cref{sec:verification} relates the text to the Lean development, and \cref{sec:literature} compares the result with the literature.

\section{The AIProver toolchain}\label{sec:aiprover}
AIProver is an open-source toolchain for theorem proving in Lean~4 that combines closed, hosted language models with open components: the Lean kernel, Mathlib, the AIProver prover model and its agentic harness~\cite{aiprover}, and an orchestration that coordinates them. Its source is available at \url{https://github.com/AIProver/AIProver}. Each role of a run names its own backend, so that any hosted service, any server with an OpenAI-compatible interface, or the open AIProver model may fill it. A run therefore needs no local GPU when hosted models fill every role, whereas the open prover model reduces the cost of proving lemmas when GPUs are available.

\input{architecture}

\paragraph{Pipeline.} A single run proceeds in three stages. In stage~A, an orchestrating model writes the definitions and the theorem in Lean. Lean then probes the hypotheses for contradictions and the statement for counterexamples, a faithfulness checker translates the Lean statement back into mathematics without seeing the source, and a judge compares that translation with the source; a mismatch returns the formalization to the orchestrator. After the formalization passes this check, the orchestrator writes a sketch, the main proof in Lean with each step stated as a lemma whose proof is omitted, and the sketch must compile. In stage~B, each lemma becomes a sequence of prover jobs, each of which runs several independent sessions with Lean tools. A lemma that resists repeated attempts is escalated to the orchestrator, which proves it, splits it, restates it, or refutes it. When the attempts of a lemma are exhausted, the orchestrator replans the proof and keeps every lemma already proved. In stage~C, the proved lemmas are assembled in dependency order, the file must compile without \lean{sorry} and with the standard axioms only, and a separate check confirms that the proved statement is exactly the target. An independent reviewer then referees the result against the source, and a writer produces a report and an informal proof.

\paragraph{Verification.} Every proposal of every model is checked by Lean before it changes the run, and a prover session counts only when its proof checks under the statement of the sketch. Since elaborating Lean can run code, every check rejects constructs that run code and runs in an operating-system sandbox without network access or credentials. Consequently, the correctness of a result rests on the Lean kernel and the statement, which the faithfulness check, the judge, and the reviewer compare with the source.

\paragraph{Projects and exploration.} An open question is pursued as a project on a shared library of verified results (\cref{fig:aiprover}), so that later runs cite earlier theorems instead of proving them again. In an exploration, several agents, each with Python, a SAT solver, Lean, and a search of the literature in its own sandbox, work on one question and share an append-only ledger of sketches, claims, and results. A referee judges each round, retires claims and open statements with a reason, and ranks the remaining obstacles, which guide the next round. Once the argument is complete, Formalize proves the results by runs in dependency order, and the proved results join the library.

\paragraph{This proof.} \Cref{thm:kaplan-bound} was proved by the single run \lean{kaplan27_01} of the pipeline above, which took about $1.8$ hours. Its orchestrator wrote the complete proof as the sketch, with Lean proofs of several of the dimension-four cases supplied to it as context, so that no prover job was started. The assembled proof compiled with the standard axioms only, and the reviewer and the writer then produced the report and the informal proof on which \cref{sec:upper} is based. \Cref{tab:roles} lists the models of the run.

\begin{table}[ht]\centering\small
\begin{tabular}{@{}ll@{}}\toprule
Role & Model\\\midrule
Orchestrator, reviewer, writer & Claude Opus~5.5\\
Faithfulness checker & Claude Sonnet~5.5\\\bottomrule
\end{tabular}
\caption{The roles of AIProver and the models that filled them in the proof of \cref{thm:kaplan-bound}.}\label{tab:roles}
\end{table}

\section{Sets that attain the bound}\label{sec:small}
A set that fills most of the space is easier to describe by the few points it misses. The following identity makes this precise for lines: the number of lines of a set and the number of lines of its complement add up to a quantity that depends only on the size of the set. So a set has as many lines as possible exactly when its complement has as few as possible.

\begin{lemma}[Complement identity]\label{lem:complement}
Let $X\subseteq\Ft^d$, $N=3^d$, and $X^c=\Ft^d\setminus X$. Then
\[
\Lines(X)+\Lines(X^c)=\frac{N(N-1)}6-\frac{N-1}2|X|+\binom{|X|}2 .
\]
\end{lemma}
\begin{proof}
We first count lines. Each of the $\binom N2$ pairs of distinct points lies on exactly one line, and each line contains $\binom32=3$ such pairs. Counting pairs line by line, $\Ft^d$ therefore contains
\[
\frac13\binom N2=\frac{N(N-1)}6
\]
lines. Similarly, the lines through a fixed point $x$ split the remaining $N-1$ points into pairs, two on each line, so $x$ lies on $(N-1)/2$ lines.

Next we write each term of the right-hand side as a sum over the lines $\ell$ of $\Ft^d$. Put $i_\ell=|\ell\cap X|$. The first term is $\sum_\ell1$. The second counts the incidences between points of $X$ and lines, since each point of $X$ lies on $(N-1)/2$ lines, and the line $\ell$ is involved in $i_\ell$ of them. The third counts the pairs of distinct points of $X$, and each such pair lies on exactly one line $\ell$, where it is one of the $\binom{i_\ell}2$ pairs of $\ell\cap X$. Hence
\[
\frac{N(N-1)}6=\sum_\ell1,\qquad\frac{N-1}2|X|=\sum_\ell i_\ell,\qquad\binom{|X|}2=\sum_\ell\binom{i_\ell}2,
\]
and the right-hand side equals
\[
\sum_\ell\Big(1-i_\ell+\binom{i_\ell}2\Big).
\]
The summand depends only on $i=i_\ell\in\{0,1,2,3\}$:
\[
\renewcommand{\arraystretch}{1.25}
\begin{array}{@{}l|*{4}{w{c}{3.6em}}@{}}
i & 0 & 1 & 2 & 3\\\hline
1-i+\binom i2 & 1 & 0 & 0 & 1\\
\ell\text{ is contained in} & X^c & \text{neither} & \text{neither} & X
\end{array}
\]
A line with $i=0$ lies in $X^c$ and a line with $i=3$ lies in $X$, whereas a line with $i=1$ or $i=2$ meets both $X$ and $X^c$ and lies in neither. So the sum counts every line of $X^c$ once, every line of $X$ once, and every other line zero times, which gives $\Lines(X^c)+\Lines(X)$.
\end{proof}

\begin{figure}[ht]\centering
\begin{tikzpicture}
\node[head] at (0.6,1.75) {A cap, $|X|=4$};
\gridpts{0,0}{{0,0},{0,1},{1,0},{1,1}}
\node[sub] at (0.6,-0.55) {$\Lines(X)=0$};
\draw[-{Latex[length=2.5mm]},line width=0.8pt] (2.1,0.6) -- (3.3,0.6);
\node[head] at (4.8,1.75) {Its complement, $|X^c|=5$};
\draw[ln] (5.4,0) -- (5.4,1.2); \draw[ln] (4.2,1.2) -- (5.4,1.2);
\gridpts{4.2,0}{{2,0},{2,1},{2,2},{0,2},{1,2}}
\node[sub] at (4.8,-0.55) {$\Lines(X^c)=12-16+6-0=2$};
\end{tikzpicture}
\caption{The complement identity in $\Ft^2$, where it reads $\Lines(X)+\Lines(X^c)=12-4|X|+\binom{|X|}2$. The cap $X$ contains no line, so its complement attains $2$, the maximum for five points. \Cref{lem:small-witness} applies the same argument in $\Ft^3$.}\label{fig:complement}
\end{figure}

We now describe, for every $n\le27$, a set $W_n$ of $n$ points with $\Mt(n)$ lines. The guiding idea is that lines are easiest to complete in a small subspace: a pair of points determines the third point of its line, and the smaller the space that contains the set, the more likely that third point is to lie in the set. The sets $W_n$ are therefore packed into as few planes as possible, and they are built in three stages, which correspond to the three ranges of $n$ below.

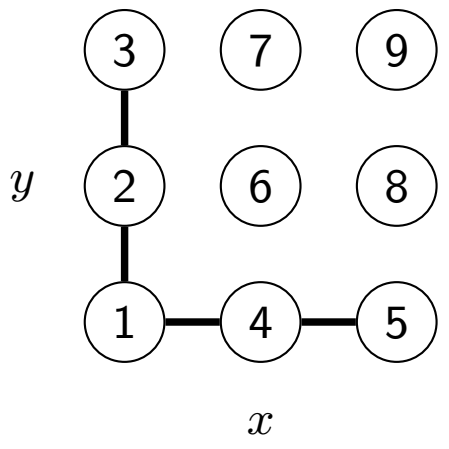
\begin{figure}[ht]\centering
\begin{tikzpicture}[x=0.9cm,y=0.9cm]
\foreach \x/\y/\i in {0/0/1,0/1/2,0/2/3,1/0/4,2/0/5,1/1/6,1/2/7,2/1/8,2/2/9}
  \node[circle,draw=black,fill=white,inner sep=0pt,minimum size=15pt,font=\sffamily\footnotesize] (p\i) at (\x,\y) {\i};
\draw[ln] (p1) -- (p2) -- (p3);
\draw[ln] (p1) -- (p4) -- (p5);
\node[sub] at (1,-0.75) {$x$};\node[sub] at (-0.75,1) {$y$};
\node[anchor=west,font=\sffamily\small] at (4.4,1) {\renewcommand{\arraystretch}{1.3}%
\begin{tabular}{@{}l|*{9}{c}@{}}
$k$ & 1 & 2 & 3 & 4 & 5 & 6 & 7 & 8 & 9\\\hline
new lines through $p_k$ & 0 & 0 & 1 & 0 & 1 & 1 & 2 & 3 & 4\\
$\Lines(P_k)$ & 0 & 0 & 1 & 1 & 2 & 3 & 5 & 8 & 12
\end{tabular}};
\end{tikzpicture}
\caption{The order $p_1,\dots,p_9$ of the plane $\Ft^2$, with $p_i$ labeled $i$ and the coordinates $x$ and $y$ running from $0$ to $2$. The table on the right lists, for each $k$, the number of lines that $p_k$ completes with $p_1,\dots,p_{k-1}$, and the number of lines of the prefix $P_k=\{p_1,\dots,p_k\}$, which equals $\Mt(k)$. The first two lines to appear, $\{p_1,p_2,p_3\}$ and $\{p_1,p_4,p_5\}$, are drawn.}\label{fig:order}
\end{figure}

\paragraph{One plane, $n\le9$.} Up to nine points fit into a single plane, and the points are added in the order
\[
p_1,\dots,p_9=(0,0),(0,1),(0,2),(1,0),(2,0),(1,1),(1,2),(2,1),(2,2)
\]
of $\Ft^2$, which \cref{fig:order} draws as a grid. The points $p_1,\dots,p_9$ complete $0,0,1,0,1,1,2,3,4$ new lines with the points before them, respectively, so that every prefix $P_k=\{p_1,\dots,p_k\}$ contains $\Mt(k)$ lines, the maximum for $k$ points. No other order therefore does better at any stage. The full plane carries $12$ lines.

\paragraph{Two partial planes, $10\le n\le17$.} Once the plane $z=0$ is full, the table stalls: $\Mt(9)=\Mt(10)=12$. A tenth point $y$ off the plane completes no line, because the third point of the line through $y$ and a point of the plane lies in the third parallel plane, which is still empty. New lines appear only once both parallel planes $z=1$ and $z=2$ are occupied: a line that leaves the plane $z=0$ meets each of the three planes once, and since $z=0$ is full, \emph{every} pair of a point $y$ at $z=1$ and a point $w$ at $z=2$ is completed by the point $-y-w$ at $z=0$. With $a$ points at $z=1$ and $b$ at $z=2$ this gives $ab$ lines across the planes, in addition to the lines inside each plane. The product $ab$ is largest when the remaining $n-9$ points are split as evenly as possible, and each part is again a prefix of the order, so that it carries $\Mt(a)$ and $\Mt(b)$ lines.

\paragraph{The complement of a cap, $18\le n\le27$.} A set of $n\ge18$ of the $27$ points of $\Ft^3$ misses only $h=27-n\le9$ points, and it is best described by the set $R$ of points it misses. For $d=3$, \cref{lem:complement} has $N=27$, $N(N-1)/6=117$ lines in all, and $(N-1)/2=13$ lines through each point, so it reads
\[
\Lines(\Ft^3\setminus R)=117-13h+\binom h2-\Lines(R).
\]
This formula can also be read as inclusion and exclusion. Of the $117$ lines of $\Ft^3$, the lines through a removed point are lost, which accounts for $13h$. A line through two removed points has then been subtracted twice, once for each of them, and since each pair of removed points lies on exactly one line, adding back $\binom h2$ corrects this. A line with all three points in $R$ has been subtracted three times and added back three times, once for each of its pairs, so it has not been removed at all, and $\Lines(R)$ subtracts it.

The first three terms depend only on $h$, so $\Ft^3\setminus R$ has the most lines when $R$ contains no line at all, that is, when $R$ is a \emph{cap}. The paraboloid $z=x^2+y^2$ is a cap of $9$ points (see the proof of \cref{lem:small-witness}), so for every $h\le9$, removing $h$ of its points leaves $117-13h+\binom h2$ lines. The paraboloid has only $9$ points, so this stage begins at $n=27-9=18$.

\medskip
The sets $W_n$ are written in $\Ft^4$, with last coordinate $0$, so that each $W_n$ is a set of $n$ cards with four properties. Explicitly, with $p_i$ as above,
\[
W_n=\begin{cases}
P_{n,0}& n\le 9,\\
P_{9,0}\cup P_{\lfloor (n-8)/2\rfloor,1}\cup P_{\lfloor (n-9)/2\rfloor,2}& 10\le n\le 17,\\
(\Ft^3\times\{0\})\setminus\{(s,t,s^2+t^2,0):(s,t)=p_i,\ i\le 27-n\}& 18\le n\le 27,
\end{cases}
\]
where $P_{j,c}=\{(p_i,c,0):i\le j\}\subseteq\Ft^4$.

\begin{lemma}\label{lem:small-witness}
For every $n\le 27$, $|W_n|=n$ and $\Lines(W_n)=\Mt(n)$.
\end{lemma}
\begin{proof}
The Lean kernel checks the size and the number of lines of all $28$ sets (\cref{sec:verification}), and each range also has a short argument by hand.

For $n\le9$ the lines of each prefix can be read off \cref{fig:order}.

For $10\le n\le17$ let $a=\lfloor(n-8)/2\rfloor$ and $b=\lfloor(n-9)/2\rfloor$, so that $a+b=n-9$. A line of $W_n$ either lies in one of the planes $z=0,1,2$ or meets each of them once. The plane $z=0$ is full and contains $12$ lines, while the other two planes contain $\Lines(P_a)=\Mt(a)$ and $\Lines(P_b)=\Mt(b)$ lines. A line that meets all three planes is determined by its points $y$ at $z=1$ and $w$ at $z=2$, since its third point $-y-w$ lies in the full plane $z=0$. Every such pair is therefore completed, and
\[
\Lines(W_n)=12+\Mt(a)+\Mt(b)+ab,
\]
which equals $\Mt(n)$ for each $10\le n\le17$; for example, $n=17$ gives $a=b=4$ and $12+1+1+16=30$.

For $n\ge18$ let $h=27-n$ and let $R$ be the set of removed points. If $R$ contained a line $\{u,u+v,u+2v\}$ with $u=(s,t,s^2+t^2)$ and $v=(v_x,v_y,v_z)\neq0$, the third coordinate $z=x^2+y^2$ would be affine along the line, so that its second difference $2(v_x^2+v_y^2)$ would vanish. Since $v_x^2+v_y^2=0$ has only the solution $v_x=v_y=0$ in $\Ft$, this forces $v_z=0$ and hence $v=0$, a contradiction. Consequently, $\Lines(R)=0$, and \cref{lem:complement} with $d=3$, $N=27$, and $|R|=h$ gives $\Lines(W_n)=117-13h+\binom h2=\Mt(n)$.
\end{proof}

\section{The upper bound}\label{sec:upper}
This section proves \cref{thm:kaplan-bound}. The text was written by the orchestration from the Lean source, and \cref{sec:verification} relates each lemma to its Lean declaration.

The proof is by strong induction on the dimension $n$, and it distinguishes three situations for a set $S$ of $m$ points. First, some nonzero vector may fail to be a difference of two points of $S$. The space can then be projected along this vector without merging points of $S$ or losing lines, and the bound follows from dimension $n-1$ (\cref{sec:transport}). Second, every nonzero vector may be a difference of two points of $S$. In a large space this is possible only if $S$ has few lines, since the points of a line repeat the same difference (\cref{sec:translations}). These two situations cover every dimension above a threshold $n_0$, which is $3$ for $m\le12$ and $4$ for $13\le m\le27$. What remains is the bound in dimensions three and four themselves, which is proved by cutting the space into three parallel hyperplanes in every possible way and averaging (\crefrange{sec:nine}{sec:base}). \Cref{sec:proof-main} assembles the steps.

Throughout, $\Lines(S)$ and $\Mt(m)$ are the number of lines of $S$ and the table of \cref{sec:result}. Since $3x=0$ in $\Ft^n$, we have $2x=-x$, and since two points lie on exactly one line, two distinct lines share at most one point.

\subsection{Projecting without losing lines}\label{sec:transport}

The induction step moves a set from dimension $n$ to dimension $n-1$, and the bound in a fixed dimension is applied to sets of smaller dimension after embedding them. Lines are defined by the linear condition that three points sum to zero, so an additive map preserves them, and it loses none as long as it does not merge two points of the set.

\begin{lemma}[Additive maps]\label{lem:lines_le_lines_image}
Let $f\colon\Ft^n\to\Ft^k$ be additive and injective on the finite set $S\subseteq\Ft^n$. Then $|f(S)|=|S|$ and $\Lines(S)\le\Lines(f(S))$.
\end{lemma}
\begin{proof}
Injectivity on $S$ gives $|f(S)|=|S|$. If $\{x,y,z\}$ is a line of $S$, then $f(x),f(y),f(z)$ are distinct points of $f(S)$ with sum $f(x+y+z)=f(0)=0$, so they form a line of $f(S)$. Distinct lines of $S$ have distinct images, again because $f$ is injective on $S$.
\end{proof}

For $n\le k$, appending $k-n$ zero coordinates is an additive and injective map $\Ft^n\to\Ft^k$. A bound for all sets of $m$ points in dimension $k$ therefore holds in every smaller dimension as well.

\begin{lemma}[Projection along an unused difference]\label{lem:proj_injOn}
Let $S\subseteq\Ft^{n}$ be finite, $n\ge1$, and let $v\ne0$ be a vector that is not a difference of two points of $S$. Then there is a set $T\subseteq\Ft^{n-1}$ with $|T|=|S|$ and $\Lines(S)\le\Lines(T)$.
\end{lemma}
\begin{proof}
We first construct an additive map $\pi\colon\Ft^{n}\to\Ft^{n-1}$ whose kernel is $\{0,v,-v\}$. Choose a coordinate $j$ with $v_j\ne0$. Since $-v$ is not a difference of two points of $S$ either, we may replace $v$ by $-v$ and assume that $v_j=1$. The map $x\mapsto x-x_jv$ is additive and makes the coordinate $j$ zero; let $\pi(x)$ be the remaining $n-1$ coordinates of $x-x_jv$. If $\pi(x)=0$, then $x=x_jv$ is a multiple of $v$.

Now let $x,y\in S$ with $\pi(x)=\pi(y)$. Then $x-y\in\{0,v,-v\}$, and since neither $v$ nor $-v$ is a difference of two points of $S$, it follows that $x=y$. So $\pi$ is injective on $S$, and \cref{lem:lines_le_lines_image} shows that $T=\pi(S)$ has the required properties.
\end{proof}

\subsection{Sets that use every difference}\label{sec:translations}

Suppose now that each of the $3^n-1$ nonzero vectors is a difference of two points of $S$. There are $m(m-1)$ ordered pairs of distinct points, so $m^2-m\ge3^n-1$, and a small set cannot realize every difference in a large space. Lines strengthen this bound. A line $\{x,x+v,x+2v\}$ realizes the difference $v$ three times, by the pairs $(x,x+v)$, $(x+v,x+2v)$, and $(x+2v,x)$, and in the same way it realizes $-v$ three times. The more lines a set has, the more often its differences repeat, and the more points it needs to realize every nonzero vector.

\begin{lemma}[Translation count]\label{lem:translation_bound}
Let $S\subseteq\Ft^n$ have $m$ points, and suppose that every nonzero vector is a difference of two points of $S$. Then
\[
m^2-m\ \ge\ (3^n-1)+4\Lines(S).
\]
\end{lemma}
\begin{proof}
For $v\ne0$ let $r(v)$ be the number of points $x\in S$ with $x+v\in S$, and let $k(v)$ be the number of lines of $S$ of the form $\{x,x+v,x+2v\}$. Two different lines of this form are disjoint, and each contributes its three points to $r(v)$, so $r(v)\ge3k(v)$. By hypothesis also $r(v)\ge1$. Consequently,
\[
r(v)\ge1+2k(v),
\]
since this is the hypothesis when $k(v)=0$, and $3k(v)\ge1+2k(v)$ when $k(v)\ge1$.

We sum this inequality over the $3^n-1$ nonzero vectors. On the left, every ordered pair of distinct points of $S$ is counted once, which gives $m(m-1)$. On the right, every line is counted for the two vectors $v$ and $-v$, so $\sum_vk(v)=2\Lines(S)$, and the factor $2$ in $2k(v)$ turns this into $4\Lines(S)$.
\end{proof}

It remains to see in which dimensions this inequality excludes a set with more than $\Mt(m)$ lines. If $\Lines(S)\ge\Mt(m)+1$, the lemma gives
\begin{equation}\label{eq:room}
m^2-m-4(\Mt(m)+1)\ \ge\ 3^n-1 ,
\end{equation}
where the left side depends only on $m$, and the right side is $80$ for $n=4$ and $242$ for $n=5$.

\begin{lemma}[The threshold dimension]\label{lem:arith}
The left side of \eqref{eq:room} is at most $72$ for $0\le m\le12$ and at most $230$ for $0\le m\le27$. Consequently, \eqref{eq:room} is false for $m\le12$ in every dimension $n\ge4$, and for $m\le27$ in every dimension $n\ge5$.
\end{lemma}
\begin{proof}
The values follow from \cref{tab:M3}. The maximum for $m\le12$ is attained at $m=12$, where $144-12-4\cdot15=72$, and the maximum for $m\le27$ is attained at $m=26$ and $m=27$, where $676-26-4\cdot105=230$ and $729-27-4\cdot118=230$.
\end{proof}

For $m=13$ the left side of \eqref{eq:room} is $169-13-68=88\ge80$, so the argument no longer applies in dimension four. This is why the threshold $n_0$ is $3$ for $m\le12$ and $4$ for $13\le m\le27$.

\subsection{At most nine points}\label{sec:nine}

We turn to the bound in dimensions three and four. For at most nine points it follows from counting the lines through each point.

\begin{lemma}[At most nine points]\label{lem:dim3_le9}
Let $S\subseteq\Ft^3$ have $m\le9$ points. Then $\Lines(S)\le\Mt(m)$.
\end{lemma}
\begin{proof}
For $p\in S$ let $\ell_p$ be the number of lines of $S$ through $p$. Every line contains three points, so $3\Lines(S)=\sum_{p\in S}\ell_p$. The lines through $p$ meet only in $p$ and use two further points each, so $\ell_p\le(m-1)/2$. With $\ell_p$ rounded down to an integer, this gives
\[
\renewcommand{\arraystretch}{1.15}
\begin{array}{@{}l|*{9}{w{c}{1.9em}}@{}}
m & 1 & 2 & 3 & 4 & 5 & 6 & 7 & 8 & 9\\\hline
\ell_p\le & 0 & 0 & 1 & 1 & 2 & 2 & 3 & 3 & 4\\
\Lines(S)\le & 0 & 0 & 1 & 1 & 3 & 4 & 7 & 8 & 12\\
\Mt(m) & 0 & 0 & 1 & 1 & 2 & 3 & 5 & 8 & 12
\end{array}
\]
which proves the claim except for $m=5,6,7$. In these cases we use the sum $\sigma=\sum_{x\in S}x$. The two points other than $p$ on a line through $p$ sum to $-p$.

For $m=5$ and $m=7$, suppose that $\ell_p=(m-1)/2$, so that the lines through $p$ cover $S$. Then $\sigma=p-\ell_pp$, which is $-p$ for $m=5$ and $-2p=p$ for $m=7$. In both cases $\sigma$ determines $p$, so at most one point of $S$ has $\ell_p=(m-1)/2$. Hence $3\Lines(S)\le2+4\cdot1=6$ for $m=5$ and $3\Lines(S)\le3+6\cdot2=15$ for $m=7$, that is, $\Lines(S)\le2$ and $\Lines(S)\le5$.

For $m=6$, suppose that $\Lines(S)=4$. Then $\sum_p\ell_p=12$, so $\ell_p=2$ for every $p\in S$. Adding the sums of the four lines, each of which is $0$, counts every point twice, so $2\sigma=0$ and $\sigma=0$. On the other hand, the two lines through a point $p$ cover five points with sum $p-2p=-p$, so the sixth point $q$ satisfies $0=\sigma=q-p$, which contradicts $q\ne p$. Hence $\Lines(S)\le3$.
\end{proof}

\subsection{Cutting the space into three levels}\label{sec:levels}

For $m=10$ the count of lines through a point gives only $\ell_p\le4$ and $\Lines(S)\le13$, one more than $\Mt(10)$, and the gap grows with $m$. The remaining cases therefore use the hyperplanes of the space.

Let $N\in\{3,4\}$. A nonzero vector $\xi\in\Ft^N$ cuts $\Ft^N$ into the three parallel hyperplanes on which $\xi_1x_1+\dots+\xi_Nx_N$ equals $0$, $1$, and $2$. The vectors $\xi$ and $-\xi$ give the same three hyperplanes, and we call the pair $\pm\xi$ a \emph{direction}, so that there are $(3^N-1)/2$ directions, $13$ for $N=3$ and $40$ for $N=4$. The parts of $S$ in the three hyperplanes are the \emph{levels} of $S$ in this direction, and their sizes $(a,b,c)$, written with $a\ge b\ge c$, form the \emph{split} of $S$.

\begin{figure}[ht]\centering
\begin{tikzpicture}
\foreach \o/\t in {0/{level of $4$ points},4/{level of $4$ points},8/{level of $3$ points}} \node[sub] at (\o+0.6,-0.6) {\t};
\draw[ln,setred] (0,0) -- (1.2,0);
\draw[mixed] (0,0.6) to[bend left=28] (4.6,0.6);
\draw[mixed] (4.6,0.6) to[bend left=28] (9.2,0.6);
\gridpts{0,0}{{0,0},{1,0},{2,0},{0,1}}
\gridpts{4,0}{{0,0},{1,0},{0,1},{1,1}}
\gridpts{8,0}{{0,0},{0,2},{2,1}}
\end{tikzpicture}
\caption{A set of $11$ points of $\Ft^3$ with the split $(4,4,3)$, drawn as three parallel planes. A line of the set lies inside one level, like the solid line, or meets every level once, like the dashed line. Since a line across is determined by its points in the two smaller levels, and one of the two smaller levels has $4$ points and the other $3$, at most $4\cdot3=12$ lines run across.}\label{fig:levels}
\end{figure}

Along a line $\{x,x+v,x+2v\}$ the value $\xi_1x_1+\dots+\xi_Nx_N$ is either constant or takes all three values. Every line of $S$ therefore lies \emph{inside} one level or runs \emph{across} all three (\cref{fig:levels}). A line across is determined by its points in the two smaller levels, so there are at most $bc$ of them. The lines inside a level are bounded by the results for smaller sets or smaller dimension, which gives the following estimate.

\begin{lemma}[Split bound]\label{lem:split}
Let $S\subseteq\Ft^N$ have $m\le27$ points, and for $N=4$ suppose that $\Lines(T)\le\Mt(|T|)$ for all $T\subseteq\Ft^3$ with $|T|\le27$. If $S$ has the split $(a,b,c)$ in some direction, then at most $\Mt(a)+\Mt(b)+\Mt(c)$ lines of $S$ lie inside the levels, at most $bc$ run across them, and
\[
\Lines(S)\le\Mt(a)+\Mt(b)+\Mt(c)+bc .
\]
\end{lemma}
\begin{proof}
Only the bound inside a level remains to be shown. Let $\xi_j\ne0$. On each of the three hyperplanes the coordinate $x_j$ is determined by the other coordinates, so deleting it is an additive map $\Ft^N\to\Ft^{N-1}$ that is injective on every level, and by \cref{lem:lines_le_lines_image} no lines are lost. For $N=3$ a level then has at most nine points, and \cref{lem:dim3_le9} applies after appending a zero coordinate. For $N=4$ the hypothesis applies.
\end{proof}

We call a split $(a,b,c)$ of $m$ \emph{viable} if $\Mt(a)+\Mt(b)+\Mt(c)+bc\ge\Mt(m)+1$, that is, if \cref{lem:split} leaves room for more than $\Mt(m)$ lines. If $S$ has more than $\Mt(m)$ lines, then its split is viable in \emph{every} direction. For example, $m=11$ has only one viable split, $(4,4,3)$ with $1+1+1+12=15$, whereas $(5,3,3)$ allows only $2+1+1+9=13$ lines. \Cref{tab:splits} lists all viable splits for $10\le m\le27$. There are $40$ of them among the $732$ splits of these sizes, and all their parts are at most $8$. A set with too many lines would therefore have to be cut almost evenly in every direction.

\begin{table}[ht]\centering\small
\renewcommand{\arraystretch}{0.97}\setlength{\tabcolsep}{4.2pt}
\begin{tabular}[t]{@{}cclcccc@{}}\toprule
$m$ & need & split & inside & across & $P$ & $T$\\\midrule
11 & 14 & $(4,4,3)$ & 3 & 12 & 15 & 9\\\addlinespace[2pt]
12 & 15 & $(4,4,4)$ & 3 & 16 & 18 & 12\\
 &  & $(5,4,3)$ & 4 & 12 & 19 & 15\\\addlinespace[2pt]
13 & 17 & $(5,4,4)$ & 4 & 16 & 22 & 18\\
 &  & $(5,5,3)$ & 5 & 15 & 23 & 21\\
 &  & $(6,4,3)$ & 5 & 12 & 24 & 25\\\addlinespace[2pt]
14 & 20 & $(5,5,4)$ & 5 & 20 & 26 & 24\\
 &  & $(6,4,4)$ & 5 & 16 & 27 & 28\\
 &  & $(6,5,3)$ & 6 & 15 & 28 & 31\\\addlinespace[2pt]
15 & 24 & $(5,5,5)$ & 6 & 25 & 30 & 30\\
 &  & $(6,5,4)$ & 6 & 20 & 31 & 34\\
 &  & $(6,6,3)$ & 7 & 18 & 33 & 41\\\addlinespace[2pt]
16 & 27 & $(6,5,5)$ & 7 & 25 & 35 & 40\\
 &  & $(6,6,4)$ & 7 & 24 & 36 & 44\\
 &  & $(7,5,4)$ & 8 & 20 & 37 & 49\\
 &  & $(7,6,3)$ & 9 & 18 & 39 & 56\\\addlinespace[2pt]
17 & 31 & $(6,6,5)$ & 8 & 30 & 40 & 50\\
 &  & $(7,5,5)$ & 9 & 25 & 41 & 55\\
 &  & $(7,6,4)$ & 9 & 24 & 42 & 59\\
 &  & $(7,7,3)$ & 11 & 21 & 45 & 71\\
 &  & $(8,5,4)$ & 11 & 20 & 44 & 70\\
\bottomrule\end{tabular}\qquad
\begin{tabular}[t]{@{}cclcccc@{}}\toprule
$m$ & need & split & inside & across & $P$ & $T$\\\midrule
18 & 37 & $(6,6,6)$ & 9 & 36 & 45 & 60\\
 &  & $(7,6,5)$ & 10 & 30 & 46 & 65\\
 &  & $(7,7,4)$ & 11 & 28 & 48 & 74\\
 &  & $(8,5,5)$ & 12 & 25 & 48 & 76\\\addlinespace[2pt]
19 & 42 & $(7,6,6)$ & 11 & 36 & 51 & 75\\
 &  & $(7,7,5)$ & 12 & 35 & 52 & 80\\
 &  & $(8,6,5)$ & 13 & 30 & 53 & 86\\
 &  & $(8,7,4)$ & 14 & 28 & 55 & 95\\\addlinespace[2pt]
20 & 48 & $(7,7,6)$ & 13 & 42 & 57 & 90\\
 &  & $(8,6,6)$ & 14 & 36 & 58 & 96\\
 &  & $(8,7,5)$ & 15 & 35 & 59 & 101\\
 &  & $(8,8,4)$ & 17 & 32 & 62 & 116\\\addlinespace[2pt]
21 & 55 & $(7,7,7)$ & 15 & 49 & 63 & 105\\
 &  & $(8,7,6)$ & 16 & 42 & 64 & 111\\
 &  & $(8,8,5)$ & 18 & 40 & 66 & 122\\\addlinespace[2pt]
22 & 63 & $(8,7,7)$ & 18 & 49 & 70 & 126\\
 &  & $(8,8,6)$ & 19 & 48 & 71 & 132\\\addlinespace[2pt]
23 & 72 & $(8,8,7)$ & 21 & 56 & 77 & 147\\\addlinespace[2pt]
24 & 82 & $(8,8,8)$ & 24 & 64 & 84 & 168\\
\bottomrule\end{tabular}
\caption{The viable splits of $m$ points for $10\le m\le27$; there are none for $m=10,25,26,27$. The column \emph{need} contains $\Mt(m)+1$. For each split, \emph{inside} is the bound $\Mt(a)+\Mt(b)+\Mt(c)$ on the lines inside the levels, \emph{across} is the bound $bc$ on the lines across them, $P$ is the number of pairs of points in a common level, and $T$ is the number of triples of points in a common level. A split is viable if the entries \emph{inside} and \emph{across} add up to at least \emph{need}.}\label{tab:splits}
\end{table}

\subsection{Averages over all directions}\label{sec:averages}

The second ingredient shows that a set cannot be cut evenly in every direction, because two points of $S$ lie in a common level for a fixed number of directions. For a given direction we count three quantities:
\begin{itemize}
\item $I$, the number of lines of $S$ inside the levels;
\item $P$, the number of pairs of points of $S$ in a common level;
\item $T$, the number of triples of points of $S$ in a common level.
\end{itemize}
The numbers $P=\binom a2+\binom b2+\binom c2$ and $T=\binom a3+\binom b3+\binom c3$ depend only on the split, and \cref{tab:splits} lists them. An even split has small $P$ and $T$, and an uneven one has large $P$ and $T$.

\begin{lemma}[Sums over all directions]\label{lem:averages}
Let $S\subseteq\Ft^N$ have $m$ points, and write $\sum$ for the sum over all directions. Then
\[
\renewcommand{\arraystretch}{1.3}
\begin{array}{@{}l|c|ccc@{}}
 & \text{directions} & \sum I & \sum P & \sum T\\\hline
N=3 & 13 & 4\Lines(S) & 4\binom m2 & \binom m3+3\Lines(S)\\
N=4 & 40 & 13\Lines(S) & 13\binom m2 & 4\binom m3+9\Lines(S)
\end{array}
\]
\end{lemma}
\begin{proof}
We count, for a fixed pair or triple of points, the directions that keep it in a common level. The points $x$ and $y$ lie in a common level of $\xi$ exactly when $\xi$ is orthogonal to $y-x\ne0$. Such $\xi$ form a subspace of dimension $N-1$, which contains $(3^{N-1}-1)/2$ pairs $\pm\xi$ with $\xi\ne0$, that is, $4$ directions for $N=3$ and $13$ for $N=4$. This gives $\sum P$. It also gives $\sum I$, since a line with two points in a common level lies inside that level.

Three points $x,y,z$ that do not form a line lie in a common level when $\xi$ is orthogonal to the two independent vectors $y-x$ and $z-x$. Such $\xi$ form a subspace of dimension $N-2$, which gives $(3^{N-2}-1)/2$ directions, $1$ for $N=3$ and $4$ for $N=4$. A triple that forms a line is kept together by $4$ and $13$ directions instead, which are $3$ and $9$ more. Counting every triple with the first number and adding the surplus for each line gives $\sum T$.
\end{proof}

The sum $\sum P$ depends only on $m$, whereas $\sum I$ and $\sum T$ grow with the number of lines. The proof of the base cases compares these sums with the values of $I$, $P$, and $T$ that the viable splits allow. In the simplest case $P$ alone is sufficient. For $m=11$ in dimension three, every direction of a set with more than $13$ lines would have the split $(4,4,3)$ and therefore $P=15$, but the average of $P$ over the $13$ directions is $4\binom{11}2/13=220/13>16$. \Cref{tab:pairs} makes the same comparison for all sizes.

\begin{table}[ht]\centering\small
\setlength{\tabcolsep}{3pt}
\begin{tabular}{@{}l*{14}{c}@{}}\toprule
$m$ & 11 & 12 & 13 & 14 & 15 & 16 & 17 & 18 & 19 & 20 & 21 & 22 & 23 & 24\\\midrule
largest $P$ & 15 & 19 & 24 & 28 & 33 & 39 & 45 & 48 & 55 & 62 & 66 & 71 & 77 & 84\\\midrule
average, $N=3$ & \textbf{16.9} & \textbf{20.3} & 24 & 28 & 32.3 & 36.9 & 41.8 & 47.1 & 52.6 & 58.5 & 64.6 & \textbf{71.1} & \textbf{77.8} & \textbf{84.9}\\
average, $N=4$ & & & \textbf{25.4} & \textbf{29.6} & \textbf{34.1} & 39 & 44.2 & \textbf{49.7} & \textbf{55.6} & 61.8 & \textbf{68.3} & \textbf{75.1} & \textbf{82.2} & \textbf{89.7}\\\bottomrule
\end{tabular}
\caption{The largest value of $P$ among the viable splits of \cref{tab:splits}, and the average of $P$ over all directions, which is $\frac4{13}\binom m2$ in dimension three and $\frac{13}{40}\binom m2$ in dimension four. Entries without a decimal point are exact, and the others are rounded to one decimal place. Where the average exceeds the largest viable value (bold), some direction has a split that is not viable, so no set of $m$ points has more than $\Mt(m)$ lines.}\label{tab:pairs}
\end{table}

\subsection{The bound in dimensions three and four}\label{sec:base}

\begin{lemma}[Dimension three]\label{lem:dim3}
Let $S\subseteq\Ft^3$ have $m\le27$ points. Then $\Lines(S)\le\Mt(m)$.
\end{lemma}
\begin{proof}
For $m\le9$ this is \cref{lem:dim3_le9}. Let $m\ge10$ and suppose that $\Lines(S)\ge\Mt(m)+1$, so that the split is viable in each of the $13$ directions. For $m=10,25,26,27$ there is no viable split, and for $m=11,12,22,23,24$ the average of $P$ exceeds its largest viable value by \cref{tab:pairs}.

For $13\le m\le21$ the pairs alone do not suffice, and the lines have to enter the comparison. The viable splits with many lines inside the levels are the uneven ones, which also have many pairs in a common level. Since the average of $P$ is fixed, the average of $I$ cannot be too large, and with $\sum I=4\Lines(S)$ this bounds $\Lines(S)$. To make this quantitative, \cref{tab:dim3} gives for each $m$ a linear inequality that holds for every viable split, as can be read off \cref{tab:splits} with the entry \emph{inside} as an upper bound for $I$. Summing it over the $13$ directions with \cref{lem:averages} bounds $\Lines(S)$ by $\Mt(m)$, which contradicts the assumption. For $m=17$ the inequality uses $T$ in place of $I$, for a reason given below, and $\sum T=680+3\Lines(S)$.
\end{proof}

\begin{table}[ht]\centering\small
\setlength{\tabcolsep}{4pt}
\begin{tabular}{@{}cllll@{}}\toprule
$m$ & Every viable split satisfies & with equality for & Sum over the $13$ directions & Hence\\\midrule
13 & $I\le5$ & $(5,5,3)$, $(6,4,3)$ & $4\Lines\le65$ & $\Lines\le16$\\
14 & $I\le6$ & $(6,5,3)$ & $4\Lines\le78$ & $\Lines\le19$\\
15 & $I\le7$ & $(6,6,3)$ & $4\Lines\le91$ & $\Lines\le22$\\
16 & $3I\le2P-49$ & $(6,5,5)$ & $12\Lines\le2\cdot480-637=323$ & $\Lines\le26$\\
17 & $T\le5P-150$ & $(6,6,5)$, $(7,5,5)$, $(8,5,4)$ & $680+3\Lines\le5\cdot544-1950=770$ & $\Lines\le30$\\
18 & $I\le P-36$ & $(6,6,6)$, $(7,6,5)$, $(8,5,5)$ & $4\Lines\le612-468=144$ & $\Lines\le36$\\
19 & $3I\le2P-67$ & $(8,6,5)$ & $12\Lines\le2\cdot684-871=497$ & $\Lines\le41$\\
20 & $3I\le2P-73$ & $(8,7,5)$, $(8,8,4)$ & $12\Lines\le2\cdot760-949=571$ & $\Lines\le47$\\
21 & $I\le P-48$ & $(7,7,7)$, $(8,7,6)$, $(8,8,5)$ & $4\Lines\le840-624=216$ & $\Lines\le54$\\\bottomrule
\end{tabular}
\caption{The inequalities for $13\le m\le21$ in dimension three, with $\Lines=\Lines(S)$. In the fourth column, $\sum P=4\binom m2$ and the constant is $13$ times the constant of the second column.}\label{tab:dim3}
\end{table}

The inequalities of \cref{tab:dim3} have a geometric origin, which \cref{fig:hull} shows for $m=18$. Plot each viable split as a point with coordinates $P$ and \emph{inside}. The average of $(P,I)$ over all directions lies on or below the region spanned by these points, because every direction contributes one of them or a point below one. For a set with $37$ lines the average is $(612/13,148/13)\approx(47.08,11.38)$, which lies above this region, and the inequality $I\le P-36$ is the line along its upper edge, through the splits $(6,6,6)$ and $(8,5,5)$. The constants for the other sizes arise in the same way, as a line that has all viable splits on or below it and the average of a set with $\Mt(m)+1$ lines above it. Where several lines serve this purpose, the table uses one with small integer coefficients. For $m=17$ no such line exists, because the average of a set with $31$ lines, $(544/13,124/13)\approx(41.85,9.54)$, falls just inside the region. The table therefore replaces $I$ by $T$, which separates uneven splits from even ones more strongly and also grows with the number of lines.

\begin{figure}[ht]\centering
\begin{tikzpicture}[x=1.9cm,y=1.05cm]
\fill[black!10] (45,9) -- (48,12) -- (48,11) -- cycle;
\draw[black!50,-{Latex[length=2mm]}] (44.4,8.4) -- (49.3,8.4) node[below=3pt,black] {$P$};
\draw[black!50,-{Latex[length=2mm]}] (44.4,8.4) -- (44.4,12.9) node[left=2pt,black] {\emph{inside}};
\foreach \x in {45,46,47,48} {\draw[black!50] (\x,8.4) -- (\x,8.3); \node[sub,below] at (\x,8.3) {\x};}
\foreach \y in {9,10,11,12} {\draw[black!50] (44.4,\y) -- (44.35,\y); \node[sub,left] at (44.35,\y) {\y};}
\draw[ln,setpurple] (44.6,8.6) -- (48.6,12.6) node[right,sub,setpurple] {$I=P-36$};
\foreach \x/\y in {45/9,46/10,48/11,48/12} \node[pt] at (\x,\y) {};
\node[sub,anchor=north west] at (45.02,9) {$(6,6,6)$};
\node[sub,anchor=north west] at (46.02,10) {$(7,6,5)$};
\node[sub,anchor=west] at (48.06,11) {$(7,7,4)$};
\node[sub,anchor=west] at (48.06,11.9) {$(8,5,5)$};
\node[diamond,fill=setred,inner sep=1.6pt] (avg) at (47.077,11.385) {};
\node[sub,setred,anchor=south east,align=right] at (46.95,11.5) {average of a set\\with $37$ lines};
\end{tikzpicture}
\caption{The four viable splits of $18$ points and the region they span. The average over the $13$ directions of $\Ft^3$ would lie above this region for a set with $37$ lines, so that no such set exists.}\label{fig:hull}
\end{figure}

\begin{lemma}[Dimension four]\label{lem:dim4}
Let $S\subseteq\Ft^4$ have $m$ points with $13\le m\le27$. Then $\Lines(S)\le\Mt(m)$.
\end{lemma}
\begin{proof}
By \cref{lem:dim3}, the hypothesis of \cref{lem:split} holds for $N=4$. Suppose that $\Lines(S)\ge\Mt(m)+1$, so that the split is viable in each of the $40$ directions. For $m=25,26,27$ there is no viable split, and for every other size except $16$, $17$, and $20$ the average of $P$ exceeds its largest viable value by \cref{tab:pairs}. In the three exceptional cases the average of $P$ is equal to the largest viable value or just below it. Since the average of $I$ does not exclude these sizes either, the proof uses the lines across the levels for $m=16$ and the triples for $m=17$ and $m=20$.

For $m=16$, every viable split in \cref{tab:splits} satisfies $bc+2P\le96$, with equality for $(6,6,4)$, where $24+72=96$, and for $(7,6,3)$, where $18+78=96$. Since $\Lines(S)-I$ is the number of lines across, which is at most $bc$, every direction satisfies $\Lines(S)-I\le96-2P$. The sum over the $40$ directions, with $\sum P=13\cdot120=1560$, is
\[
40\Lines(S)-13\Lines(S)\le40\cdot96-2\cdot1560=720,
\]
so $\Lines(S)\le720/27<27$, a contradiction.

For $m=17$, every viable split satisfies $T\le5P-150$, as in \cref{tab:dim3}. Here $\sum T=4\cdot680+9\Lines(S)$ and $\sum P=13\cdot136=1768$, so
\[
2720+9\Lines(S)\le5\cdot1768-40\cdot150=2840,
\]
and $\Lines(S)\le13$, a contradiction. For $m=20$, every viable split satisfies $2T\le11P-446$, with equality for $(8,6,6)$, where $192=638-446$. Here $\sum T=4\cdot1140+9\Lines(S)$ and $\sum P=13\cdot190=2470$, so
\[
9120+18\Lines(S)\le11\cdot2470-40\cdot446=9330,
\]
and $\Lines(S)\le11$, again a contradiction.
\end{proof}

\subsection{Proof of the theorem}\label{sec:proof-main}

We prove \cref{thm:kaplan-bound} by strong induction on the dimension $n$. Let $S\subseteq\Ft^n$ have $m\le27$ points, assume the bound in all smaller dimensions, and let $n_0=3$ if $m\le12$ and $n_0=4$ if $m\ge13$. By \cref{lem:dim3,lem:dim4}, the bound holds for all sets of $m$ points in dimension $n_0$.

If $n\le n_0$, we append $n_0-n$ zero coordinates to the points of $S$. By \cref{lem:lines_le_lines_image}, this does not decrease the number of lines, so $\Lines(S)\le\Mt(m)$ follows from the bound in dimension $n_0$.

If $n>n_0$, suppose for contradiction that $\Lines(S)\ge\Mt(m)+1$. If every nonzero vector is a difference of two points of $S$, then \cref{lem:translation_bound} gives \eqref{eq:room}, which is false by \cref{lem:arith}, since $n\ge n_0+1$. Otherwise some nonzero vector is not such a difference, and \cref{lem:proj_injOn} provides a set of $m$ points in $\Ft^{n-1}$ with at least $\Lines(S)>\Mt(m)$ lines, which contradicts the induction hypothesis. \qed

\section{Verification}\label{sec:verification}
\Cref{thm:kaplan-bound} is the theorem \lean{Kaplan27.solution}, which reads as follows in the Lean source, where \lean{lines S} counts the three-element subsets of \lean{S} with sum zero and \lean{M3} is the table $\Mt$.

\begin{Verbatim}[commandchars=\\\{\},breaklines=true]
\PY{k+kn}{def}\PY{+w}{ }\PY{n}{lines}\PY{+w}{ }\PY{o}{\PYZob{}}\PY{n}{n}\PY{+w}{ }\PY{o}{:}\PY{+w}{ }\PY{n}{ℕ}\PY{o}{\PYZcb{}}\PY{+w}{ }\PY{o}{(}\PY{n}{S}\PY{+w}{ }\PY{o}{:}\PY{+w}{ }\PY{n}{Finset}\PY{+w}{ }\PY{o}{(}\PY{n}{Fin}\PY{+w}{ }\PY{n}{n}\PY{+w}{ }\PY{n+nb+bp}{→}\PY{+w}{ }\PY{n}{ZMod}\PY{+w}{ }\PY{l+m+mi}{3}\PY{o}{)}\PY{o}{)}\PY{+w}{ }\PY{o}{:}\PY{+w}{ }\PY{n}{ℕ}\PY{+w}{ }\PY{o}{:=}
\PY{+w}{  }\PY{o}{(}\PY{o}{(}\PY{n}{S}\PY{n+nb+bp}{.}\PY{n}{powersetCard}\PY{+w}{ }\PY{l+m+mi}{3}\PY{o}{)}\PY{n+nb+bp}{.}\PY{n}{filter}\PY{+w}{ }\PY{k}{fun}\PY{+w}{ }\PY{n}{T}\PY{+w}{ }\PY{n+nb+bp}{=\PYZgt{}}\PY{+w}{ }\PY{n+nb+bp}{∑}\PY{+w}{ }\PY{n}{x}\PY{+w}{ }\PY{n+nb+bp}{∈}\PY{+w}{ }\PY{n}{T}\PY{o}{,}\PY{+w}{ }\PY{n}{x}\PY{+w}{ }\PY{n+nb+bp}{=}\PY{+w}{ }\PY{l+m+mi}{0}\PY{o}{)}\PY{n+nb+bp}{.}\PY{n}{card}

\PY{k+kn}{def}\PY{+w}{ }\PY{n}{M3}\PY{+w}{ }\PY{o}{(}\PY{n}{m}\PY{+w}{ }\PY{o}{:}\PY{+w}{ }\PY{n}{ℕ}\PY{o}{)}\PY{+w}{ }\PY{o}{:}\PY{+w}{ }\PY{n}{ℕ}\PY{+w}{ }\PY{o}{:=}
\PY{+w}{  }\PY{o}{[}\PY{l+m+mi}{0}\PY{o}{,}\PY{+w}{ }\PY{l+m+mi}{0}\PY{o}{,}\PY{+w}{ }\PY{l+m+mi}{0}\PY{o}{,}\PY{+w}{ }\PY{l+m+mi}{1}\PY{o}{,}\PY{+w}{ }\PY{l+m+mi}{1}\PY{o}{,}\PY{+w}{ }\PY{l+m+mi}{2}\PY{o}{,}\PY{+w}{ }\PY{l+m+mi}{3}\PY{o}{,}\PY{+w}{ }\PY{l+m+mi}{5}\PY{o}{,}\PY{+w}{ }\PY{l+m+mi}{8}\PY{o}{,}\PY{+w}{ }\PY{l+m+mi}{12}\PY{o}{,}\PY{+w}{ }\PY{l+m+mi}{12}\PY{o}{,}\PY{+w}{ }\PY{l+m+mi}{13}\PY{o}{,}\PY{+w}{ }\PY{l+m+mi}{14}\PY{o}{,}\PY{+w}{ }\PY{l+m+mi}{16}\PY{o}{,}\PY{+w}{ }\PY{l+m+mi}{19}\PY{o}{,}\PY{+w}{ }\PY{l+m+mi}{23}\PY{o}{,}\PY{+w}{ }\PY{l+m+mi}{26}\PY{o}{,}\PY{+w}{ }\PY{l+m+mi}{30}\PY{o}{,}
\PY{+w}{   }\PY{l+m+mi}{36}\PY{o}{,}\PY{+w}{ }\PY{l+m+mi}{41}\PY{o}{,}\PY{+w}{ }\PY{l+m+mi}{47}\PY{o}{,}\PY{+w}{ }\PY{l+m+mi}{54}\PY{o}{,}\PY{+w}{ }\PY{l+m+mi}{62}\PY{o}{,}\PY{+w}{ }\PY{l+m+mi}{71}\PY{o}{,}\PY{+w}{ }\PY{l+m+mi}{81}\PY{o}{,}\PY{+w}{ }\PY{l+m+mi}{92}\PY{o}{,}\PY{+w}{ }\PY{l+m+mi}{104}\PY{o}{,}\PY{+w}{ }\PY{l+m+mi}{117}\PY{o}{]}\PY{n+nb+bp}{.}\PY{n}{getD}\PY{+w}{ }\PY{n}{m}\PY{+w}{ }\PY{l+m+mi}{0}

\PY{k+kn}{theorem}\PY{+w}{ }\PY{n}{solution}\PY{+w}{ }\PY{o}{:}\PY{+w}{ }\PY{n+nb+bp}{∀}\PY{+w}{ }\PY{o}{(}\PY{n}{n}\PY{+w}{ }\PY{o}{:}\PY{+w}{ }\PY{n}{ℕ}\PY{o}{)}\PY{+w}{ }\PY{o}{(}\PY{n}{S}\PY{+w}{ }\PY{o}{:}\PY{+w}{ }\PY{n}{Finset}\PY{+w}{ }\PY{o}{(}\PY{n}{Fin}\PY{+w}{ }\PY{n}{n}\PY{+w}{ }\PY{n+nb+bp}{→}\PY{+w}{ }\PY{n}{ZMod}\PY{+w}{ }\PY{l+m+mi}{3}\PY{o}{)}\PY{o}{)}\PY{o}{,}
\PY{+w}{    }\PY{n}{S}\PY{n+nb+bp}{.}\PY{n}{card}\PY{+w}{ }\PY{n+nb+bp}{≤}\PY{+w}{ }\PY{l+m+mi}{27}\PY{+w}{ }\PY{n+nb+bp}{→}\PY{+w}{ }\PY{n}{lines}\PY{+w}{ }\PY{n}{S}\PY{+w}{ }\PY{n+nb+bp}{≤}\PY{+w}{ }\PY{n}{M3}\PY{+w}{ }\PY{n}{S}\PY{n+nb+bp}{.}\PY{n}{card}
\end{Verbatim}

It is checked by Lean~4.23.0 with Mathlib and depends only on the axioms \lean{propext}, \lean{Classical.choice}, and \lean{Quot.sound}. The finite enumerations are evaluated by the Lean kernel, without trust in compiled code. \Cref{lem:small-witness} is the pair of theorems \lean{solution_W_card} and \lean{solution_W_sets}, which the kernel checks with \lean{decide +kernel}, and \cref{lem:complement} with $d=3$ is \lean{complement_identities}. \Cref{tab:lean} lists the Lean declaration of each lemma of \cref{sec:upper}.

The text was written from the Lean source and is not itself machine-checked. The hand arguments of \cref{lem:small-witness} are not part of the formal proof, which checks the $28$ sets by enumeration. \Cref{sec:upper} counts lines, pairs, and triples of points, whereas the Lean source counts ordered pairs and triples. With the notation of \cref{sec:averages}, the source uses for each direction the quantities
\[
m+6I,\qquad a^2+b^2+c^2=m+2P,\qquad a^3+b^3+c^3+6abc=18T-6(m-3)P+m+6\tbinom m3 ,
\]
and its inequalities for the viable splits become those of \cref{sec:base} under this translation. The two texts differ in the treatment of two sizes. For $m=17$ and $m=20$ in dimension four, the Lean proof does not rely on the bounds in dimension three. It bounds the lines inside small levels directly, treats separately the at most one direction with a level of at least $14$ or $15$ points, respectively, and deduces the case $m=17$ in dimension three from dimension four. The text uses the same inequalities between $P$ and $T$, but obtains the viable splits from \cref{lem:split}.

\begin{table}[!t]\centering\small
\begin{tabular}{@{}lll@{}}
\toprule
Lemma & Content & Lean declaration \\
\midrule
\cref{lem:lines_le_lines_image} & Additive maps & \lean{KG.image_lines}, \lean{KG.emb_inj} \\
\cref{lem:proj_injOn} & Projection along an unused difference & \lean{KG.project}, \lean{KG.proj_ker} \\
\cref{lem:translation_bound} & Translation count & \lean{KG.count}, \lean{KG.local_bound} \\
\cref{lem:arith} & Threshold dimension & \lean{KG.fact4}, \lean{KG.fact5} \\
\cref{lem:dim3_le9} & At most nine points & \lean{KB.upto9} \\
\cref{lem:split} & Split bound & \lean{KF3.dir_facts}, \lean{KF4.dir_facts} \\
\cref{lem:averages} & Sums over all directions & \lean{Dsum}, \lean{Qsum} in \lean{KF3}, \lean{KF4}; \lean{K17.S17.Hsum} \\
\cref{lem:dim3} & Dimension three & \lean{KF3.F3all} \\
\cref{lem:dim4} & Dimension four & \lean{KF4.F4all} \\
\cref{thm:kaplan-bound} & The theorem & \lean{Kaplan27.solution} \\
\bottomrule
\end{tabular}
\caption{The lemmas of \cref{sec:upper} and the Lean declarations that contain them, in the namespace \lean{Kaplan27}.}\label{tab:lean}
\end{table}

\section{Relation to the literature}\label{sec:literature}
The literature search for this section was carried out on December 12, 2026, and covered general web searches for the maximum number of SETs, lines, three-term progressions, and solutions of $x+y+z=0$ in $\Ft^n$, together with the entries of the OEIS, the cited papers, and their references.

Kaplan~\cite{kaplan} stated \cref{conj:kaplan} and observed that the maximum determines the minimum as well. \Cref{cor:kaplan} proves the conjecture for $1\le m\le27$, whereas for $28\le m\le81$ the companion paper~\cite{companion} determines the value in the smallest dimension $d=4$ and leaves dimensions $n\ge5$ open.

Stevens, Wilson, and Kelley~\cite{swk} proved the values for $3\le n\le12$ in four dimensions, of which the value $14$ for $n=12$ is attributed to de Bruijn, and computed the maxima in three dimensions by exhaustive search. These are the values $\Mt(m)$, recorded as sequence A380167 of the OEIS~\cite{oeis}. Stevens~\cite{stevens} proved the values for $13\le n\le16$ in November 2026. The same paper states that the maximum for $n>16$ is an open question and conjectures that it agrees with the three-dimensional value, which \cref{thm:kaplan-bound,lem:small-witness} confirm for $17\le n\le27$.

No source was found that proves the conjecture of Kaplan for all $m\le27$, or the maximum for four properties for any $17\le n\le27$. The search is limited in two respects, since an automated listing of recent arXiv submissions was not available, although a web search restricted to arXiv returned no later work, and the literature cited only through other papers, in particular de Bruijn's article, was not consulted directly.

\section{Conclusion}\label{sec:conclusion}
\Cref{thm:kaplan-bound} shows that at most $27$ points of $\Ft^n$ contain no more lines than the best set of the same size in $\Ft^3$, in every dimension $n$, which settles Kaplan's Conjecture 2012.1 for $m\le27$ and shows that the maximum number of SETs among at most $27$ cards does not depend on the number of properties. To our knowledge, the bound was not previously proved for $17\le m\le27$. The proof was produced with AIProver and is verified in Lean on the standard axioms, whereas the present text was written from the Lean source. The conjecture for $28\le m\le81$ in dimensions $n\ge5$ remains open.

\end{document}

%% file: cards.tex
\begin{figure}[ht]\centering
\begin{tikzpicture}
\node[head] at (1.45,1.0) {Three cards};\node[head,anchor=west] at (3.75,1.0) {Coordinates mod 3};
\draw[rounded corners=3pt,line width=0.6pt,fill=white] (-0.62,-0.42) rectangle (0.62,0.42);
\draw[fill=setred,draw=setred,line width=0.6pt] (0.000,0.300) -- (0.130,-0.000) -- (0.000,-0.300) -- (-0.130,-0.000) -- cycle;
\node[sub] at (0.00,-0.62) {$(0,0,0,0)$};
\draw[rounded corners=3pt,line width=0.6pt,fill=white] (0.83,-0.42) rectangle (2.07,0.42);
\draw[draw=setgreen,pattern={Lines[angle=0,distance=1.6pt,line width=0.45pt]},pattern color=setgreen,line width=0.6pt,rounded corners=0.12cm] (1.150,-0.300) rectangle (1.390,0.300);
\draw[draw=setgreen,pattern={Lines[angle=0,distance=1.6pt,line width=0.45pt]},pattern color=setgreen,line width=0.6pt,rounded corners=0.12cm] (1.510,-0.300) rectangle (1.750,0.300);
\node[sub] at (1.45,-0.62) {$(1,1,1,1)$};
\draw[rounded corners=3pt,line width=0.6pt,fill=white] (2.28,-0.42) rectangle (3.52,0.42);
\draw[draw=setpurple,fill=white,line width=0.6pt] (2.430,-0.300) to[out=95,in=-80] (2.490,-0.000) to[out=100,in=-95] (2.410,0.270) to[out=60,in=150] (2.650,0.300) to[out=-85,in=100] (2.590,-0.000) to[out=-80,in=85] (2.670,-0.270) to[out=-120,in=-30] cycle;
\draw[draw=setpurple,fill=white,line width=0.6pt] (2.790,-0.300) to[out=95,in=-80] (2.850,-0.000) to[out=100,in=-95] (2.770,0.270) to[out=60,in=150] (3.010,0.300) to[out=-85,in=100] (2.950,-0.000) to[out=-80,in=85] (3.030,-0.270) to[out=-120,in=-30] cycle;
\draw[draw=setpurple,fill=white,line width=0.6pt] (3.150,-0.300) to[out=95,in=-80] (3.210,-0.000) to[out=100,in=-95] (3.130,0.270) to[out=60,in=150] (3.370,0.300) to[out=-85,in=100] (3.310,-0.000) to[out=-80,in=85] (3.390,-0.270) to[out=-120,in=-30] cycle;
\node[sub] at (2.90,-0.62) {$(2,2,2,2)$};
\node[anchor=west,align=left,font=\sffamily\scriptsize] at (3.75,-0.00) {\textbf{A SET}: every property differs\\coordinate sum $(0,0,0,0)$};
\draw[rounded corners=3pt,line width=0.6pt,fill=white] (-0.62,-1.97) rectangle (0.62,-1.13);
\draw[fill=setred,draw=setred,line width=0.6pt] (0.000,-1.250) -- (0.130,-1.550) -- (0.000,-1.850) -- (-0.130,-1.550) -- cycle;
\node[sub] at (0.00,-2.17) {$(0,0,0,0)$};
\draw[rounded corners=3pt,line width=0.6pt,fill=white] (0.83,-1.97) rectangle (2.07,-1.13);
\draw[draw=setred,pattern={Lines[angle=0,distance=1.6pt,line width=0.45pt]},pattern color=setred,line width=0.6pt] (1.270,-1.250) -- (1.400,-1.550) -- (1.270,-1.850) -- (1.140,-1.550) -- cycle;
\draw[draw=setred,pattern={Lines[angle=0,distance=1.6pt,line width=0.45pt]},pattern color=setred,line width=0.6pt] (1.630,-1.250) -- (1.760,-1.550) -- (1.630,-1.850) -- (1.500,-1.550) -- cycle;
\node[sub] at (1.45,-2.17) {$(1,0,0,1)$};
\draw[rounded corners=3pt,line width=0.6pt,fill=white] (2.28,-1.97) rectangle (3.52,-1.13);
\draw[draw=setred,fill=white,line width=0.6pt] (2.540,-1.250) -- (2.670,-1.550) -- (2.540,-1.850) -- (2.410,-1.550) -- cycle;
\draw[draw=setred,fill=white,line width=0.6pt] (2.900,-1.250) -- (3.030,-1.550) -- (2.900,-1.850) -- (2.770,-1.550) -- cycle;
\draw[draw=setred,fill=white,line width=0.6pt] (3.260,-1.250) -- (3.390,-1.550) -- (3.260,-1.850) -- (3.130,-1.550) -- cycle;
\node[sub] at (2.90,-2.17) {$(2,0,0,2)$};
\node[anchor=west,align=left,font=\sffamily\scriptsize] at (3.75,-1.55) {\textbf{A SET}: color and shape agree,\\number and shading differ\\coordinate sum $(0,0,0,0)$};
\draw[rounded corners=3pt,line width=0.6pt,fill=white] (-0.62,-3.52) rectangle (0.62,-2.68);
\draw[fill=setred,draw=setred,line width=0.6pt] (0.000,-2.800) -- (0.130,-3.100) -- (0.000,-3.400) -- (-0.130,-3.100) -- cycle;
\node[sub] at (0.00,-3.72) {$(0,0,0,0)$};
\draw[rounded corners=3pt,line width=0.6pt,fill=white] (0.83,-3.52) rectangle (2.07,-2.68);
\draw[fill=setred,draw=setred,line width=0.6pt] (1.270,-2.800) -- (1.400,-3.100) -- (1.270,-3.400) -- (1.140,-3.100) -- cycle;
\draw[fill=setred,draw=setred,line width=0.6pt] (1.630,-2.800) -- (1.760,-3.100) -- (1.630,-3.400) -- (1.500,-3.100) -- cycle;
\node[sub] at (1.45,-3.72) {$(1,0,0,0)$};
\draw[rounded corners=3pt,line width=0.6pt,fill=white] (2.28,-3.52) rectangle (3.52,-2.68);
\draw[fill=setgreen,draw=setgreen,line width=0.6pt] (2.720,-2.800) -- (2.850,-3.100) -- (2.720,-3.400) -- (2.590,-3.100) -- cycle;
\draw[fill=setgreen,draw=setgreen,line width=0.6pt] (3.080,-2.800) -- (3.210,-3.100) -- (3.080,-3.400) -- (2.950,-3.100) -- cycle;
\node[sub] at (2.90,-3.72) {$(1,1,0,0)$};
\node[anchor=west,align=left,font=\sffamily\scriptsize] at (3.75,-3.10) {\textbf{No SET}: $1$, $2$, and $2$ symbols (coordinates $0,1,1$)\\are neither all equal nor all different\\coordinate sum $(2,1,0,0)$};
\draw[black!40] (-0.75,-0.9) -- (9.2,-0.9); \draw[black!40] (-0.75,-2.45) -- (9.2,-2.45);
\end{tikzpicture}
\caption{Cards as points of $\Ft^4$. A card shows one, two, or three symbols of one color (red, green, or purple), one shape (diamond, oval, or squiggle), and one shading (solid, striped, or open). Each property is encoded as $0$, $1$, or $2$ in the order listed, so that a card with $k$ symbols has first coordinate $k-1$. Three cards form a SET when every property is the same on all three or different on all three, which holds exactly when their coordinates sum to zero modulo $3$, that is, when the cards form a line.}\label{fig:cards}
\end{figure}

%% file: architecture.tex
\begin{figure}[ht]\centering
\definecolor{prove}{RGB}{226,120,20}\definecolor{autof}{RGB}{38,92,180}
\definecolor{library}{RGB}{245,196,66}\definecolor{panel}{RGB}{242,242,242}
\resizebox{\textwidth}{!}{%
\begin{tikzpicture}[font=\sffamily\small,
  band/.style={draw=black!60,dashed,fill=panel,rounded corners=2pt},
  box/.style={draw=black!70,fill=white,rounded corners=3pt,align=center,inner sep=4pt},
  role/.style={box,fill=blue!6,minimum height=1.0cm},
  entry/.style={box,text width=2.7cm,execute at begin node={\hyphenpenalty=10000\relax},minimum height=1.05cm,align=left},
  flow/.style={-{Latex[length=2.2mm]},line width=0.7pt},
  big/.style={-{Latex[length=3mm]},line width=3pt,black!35}]

\draw[band] (1.6,9.0) rectangle (21.3,10.6);
\node[anchor=north west] at (1.7,10.55) {\textbf{Autopilot} (optional, starts the next task within an approved budget)};
\node[box,draw=prove,text=prove] (ap1) at (4.6,9.45) {next round, or a strategy review};
\node[box,draw=autof,text=autof] (ap2) at (13.3,9.45) {Formalize in mode autoformalize};
\node[box] (ap3) at (19.0,9.45) {Write once all are proved};
\draw[flow] (ap1) -- (4.6,8.6); \draw[flow] (ap2) -- (13.3,8.6); \draw[flow] (ap3) -- (19.0,8.6);

\node[align=center] at (0.55,6.9) {\textbf{Goal}\\theorem};
\node[align=center] at (0.55,5.2) {\textbf{Sources}\\proof\\(optional)};
\draw[big] (1.1,6.05) -- (1.55,6.05);

\draw[band] (1.6,3.6) rectangle (7.6,8.6);
\node[anchor=north west] at (1.7,8.55) {\textbf{Explore} (rounds of agents)};
\node[role,text width=2.9cm] (agents) at (3.55,6.9) {Agents (1 to 8)\\[-1pt]{\footnotesize proof, refute, ledger}};
\node[role,text width=1.2cm] (ref) at (6.65,6.9) {Referee};
\draw[flow] (agents) -- (ref);
\node[box,draw=prove,text width=2.5cm,align=left] at (4.45,5.15) {\textbf{Review}\\[-1pt]{\footnotesize strategy, when rounds stall}};
\draw[flow,<->] (2.3,6.35) -- (2.3,3.0);
\node[anchor=west,font=\sffamily\footnotesize] at (2.4,3.95) {post and read};
\draw[flow] (6.95,6.35) -- (6.95,3.0);
\node[anchor=east,font=\sffamily\footnotesize,align=right] at (6.85,3.95) {claims, results,\\ranking};

\node[font=\sffamily\footnotesize,text=prove] at (9.05,8.25) {argument};
\node[box,minimum height=1.6cm,text width=1.45cm] (appr) at (9.05,6.9) {\textbf{Approval}\\{\footnotesize optional}};
\draw[big] (7.65,6.9) -- (8.1,6.9);
\draw[big] (10.0,6.9) -- (10.45,6.9);
\draw[flow,dashed,prove] (8.55,6.1) -- (8.55,3.0);
\node[anchor=west,font=\sffamily\footnotesize,text=prove] at (8.6,5.55) {changes};
\node[font=\sffamily\footnotesize,text=autof,align=center] (given) at (9.6,4.35) {proof given\\(auto-\\formalize)};

\draw[band] (10.5,3.6) rectangle (16.2,8.6);
\node[anchor=north west,align=left] at (10.6,8.55) {\textbf{Formalize} (one run per result)\\[-1pt]{\footnotesize in dependency order}};
\foreach \i/\x/\s/\c in {1/11.35/proved/green!50!black,2/13.3/proved/green!50!black,3/15.25/unproved/red!70!black}
  \node[box,text width=1.3cm,minimum height=1.1cm] (r\i) at (\x,6.75) {\textbf{R\i}\\{\footnotesize\color{\c}\s}};
\draw[flow] (r1) -- (r2); \draw[flow] (r2) -- (r3);
\node[cylinder,shape border rotate=90,aspect=0.25,draw=black!70,fill=library,minimum width=2.4cm,minimum height=1.3cm,align=center] (lib) at (12.9,4.35) {\textbf{Verified}\\\textbf{library}};
\draw[flow] (11.9,6.15) -- (11.9,5.0);
\node[anchor=east,font=\sffamily\footnotesize] at (11.85,5.55) {extends};
\draw[flow] (13.3,6.15) -- (13.3,5.0);
\draw[flow] (given.east) -- (lib.west);
\draw[flow,dashed,prove] (15.25,6.15) -- (15.25,3.0);

\draw[band] (17.3,3.6) rectangle (21.3,8.6);
\node[anchor=north west] at (17.4,8.55) {\textbf{Write} (the paper)};
\node[role,text width=1.6cm] (writer) at (19.3,6.9) {Writer};
\node[box,text width=2.9cm] (paper) at (19.3,4.7) {\textbf{Project paper}\\{\footnotesize every result proved in Lean}};
\draw[flow] (writer) -- (paper);
\draw[big] (16.3,6.9) -- (17.2,6.9);
\node[font=\sffamily\footnotesize] at (16.75,7.3) {results};

\draw[band] (1.6,-0.2) rectangle (21.3,3.0);
\node[anchor=north west] at (1.7,2.95) {\textbf{Project ledger} (append-only, read by every task)};
\node[anchor=north east,font=\sffamily\footnotesize,text=prove] at (21.2,2.9) {in mode prove, unproved lemmas become open statements};
\foreach \t/\d/\c [count=\i] in {Open statement/with its reason/black!70,Claim/relied on without Lean/black!70,Result/Lean-checked or on paper/green!50!black,Refutation/of a claim or statement/red!70!black,Ranking/priority and obstacles/black!70,Retirement/of an earlier entry/black!70}
  \node[entry,draw=\c] at ({1.6+3.28*(\i-0.5)},1.45) {\textbf{\t}\\[-1pt]{\footnotesize\d}};
\draw[flow] (1.9,0.45) -- node[fill=panel,font=\sffamily\footnotesize] {in order of posting} (21.0,0.45);

\node[anchor=west,font=\sffamily\footnotesize] at (-1.0,2.75) {mode};
\fill[prove] (-0.95,1.9) rectangle (-0.8,2.4); \node[anchor=west,font=\sffamily\footnotesize,text=prove] at (-0.75,2.15) {prove};
\fill[autof] (-0.95,1.1) rectangle (-0.8,1.6); \node[anchor=west,font=\sffamily\footnotesize,text=autof,align=left] at (-0.75,1.35) {auto-\\formalize};
\end{tikzpicture}}
\caption{The architecture of an AIProver project. In Explore, rounds of agents post sketches, claims, and results to the project ledger, an append-only record that every task reads and in which a correction is a later entry that retires an earlier one. A referee judges each round and ranks the remaining obstacles. An optional approval holds the argument before any Lean work begins. Formalize then proves the results by one run per result in dependency order, and each proved result extends the verified library. Finally, Write produces the paper. An optional autopilot starts the next task within an approved budget. Orange marks mode prove, in which the argument is found, and blue marks mode autoformalize, in which it is given.}\label{fig:aiprover}
\end{figure}